\documentclass[11pt,reqno]{amsart}

\usepackage[T1]{fontenc}
\usepackage[utf8]{inputenc}
\usepackage{amsmath,amssymb,amsthm}
\usepackage{hyperref}
\hypersetup{colorlinks=true,linkcolor=blue,citecolor=blue,urlcolor=blue}

\numberwithin{equation}{section}
\newtheorem{theorem}{Theorem}[section]
\newtheorem{proposition}[theorem]{Proposition}
\newtheorem{lemma}[theorem]{Lemma}
\theoremstyle{definition}
\newtheorem{remark}[theorem]{Remark}

\DeclareMathOperator{\divergence}{div}

\newcommand{\R}{\mathbb R}
\newcommand{\D}{\mathcal D}

\title[Mode transition for graded heat diffusion]
{A unique mode transition for heat diffusion with power-law conductivity on a ball}

\author[R.~N.~Dhara]{Raj Narayan Dhara}
\address{Faculty of Mathematics, Wrocław University of Science and Technology,
\newline\indent
27 Wybrze\.ze Stanis\l{}awa Wyspia\'nskiego,  50-370 Wroc\l{}aw, Poland
}
\email{raj.dhara@pwr.edu.pl, rndhara@gmail.com}
\date{}

\begin{document}
\begin{abstract}
Motivated by transient heat diffusion in a radially graded material with constant volumetric heat capacity, we study the Dirichlet realization of
\[
-\divergence\bigl(|x|^\alpha\nabla u\bigr)=\lambda u
\quad\text{in the unit ball }B_1\subset\R^n,
\]
for \(n\geq2\) and \(0\leq\alpha<2\). 
The coefficient \(|x|^\alpha\) represents an idealized power-law radial conductivity profile that vanishes at the center when \(\alpha>0\).
Separation into spherical harmonics reduces the competition for the second eigenvalue to the radial mode associated with the second positive Bessel zero and the degree-one angular mode associated with the first. We prove that these two branches cross exactly once as \(\alpha\) varies.
Consequently, the slowest sign-changing relaxation mode switches from a degree-one angular mode to a radial mode at a unique critical exponent; at the crossing, the second eigenspace has dimension \(n+1\).
\end{abstract}

\maketitle

\\

\section{Introduction}

Let \(B_r=\{x\in\R^n:|x|<r,\ r>0\}\), where \(n\geq2\), and consider the weighted Dirichlet eigenvalue problem
\begin{equation}\label{eq:main}
\begin{cases}
-\divergence\bigl(|x|^\alpha\nabla u\bigr)=\lambda u &\text{in }B_1,\\
u=0&\text{on }\partial B_1,
\end{cases}
\qquad 0\leq\alpha<2.
\end{equation}
The coefficient degenerates at the center when \(\alpha>0\).
To describe the energy of functions concentrated near the origin, fix a nonzero \(\phi\in C_c^\infty(B_1)\) and set \(u_\varepsilon(x)=\varepsilon^{-n/2}\phi(x/\varepsilon)\in C_c^\infty(B_\varepsilon)\) for an $\varepsilon>0$. Then \(\|u_\varepsilon\|_{L^2(B_1)}=\|\phi\|_{L^2(B_1)}\), while
\[
\frac{\displaystyle\int_{B_1}|x|^\alpha|\nabla u_\varepsilon|^2\,dx}
{\displaystyle\int_{B_1}|u_\varepsilon|^2\,dx}
=
\varepsilon^{\alpha-2}
\frac{\displaystyle\int_{B_1}|y|^\alpha|\nabla\phi|^2\,dy}
{\displaystyle\int_{B_1}|\phi|^2\,dy}.
\]
Thus Rayleigh quotient diverges as \(\varepsilon\to 0\) when \(\alpha<2\). This scaling motivates the range considered here.

The associated quadratic form is
\[
\mathfrak a_\alpha[u]=\int_{B_1}|x|^\alpha|\nabla u|^2\,dx.
\]
We use the Friedrichs realization determined by the closure of \(C_c^\infty(B_1)\) in the norm
\[
\|u\|_{\D_\alpha}^2
=\int_{B_1}|x|^\alpha|\nabla u|^2\,dx+\int_{B_1}|u|^2\,dx.
\]
In particular, the eigenvalue problem is the divergence form problem in \eqref{eq:main}; it is distinct from the weighted measure problem \(-\Delta u=\lambda |x|^\alpha u\).

When \(\alpha=0\), problem \eqref{eq:main} is the usual Dirichlet Laplacian. This endpoint is included in the theorem and gives the initial, degree-one regime.

Our main result identifies the second eigenvalue and gives the precise transition in \(\alpha\). We use the following notation for the Bessel orders and the associated eigenvalue formulas obtained by separation of variables. Their derivation from \eqref{eq:main}, together with the proof that they exhaust the spectrum, is given in Section~\ref{sec:spectral-separation}.
For \(\ell\geq0\), let
\[
\begin{aligned}
\nu_\ell(\alpha)
&=\frac{2}{2-\alpha}
\sqrt{\ell(\ell+n-2)+\frac{(n+\alpha-2)^2}{4}},\\
\lambda_{\ell,k}(\alpha)
&=\frac{(2-\alpha)^2}{4}\,j_{\nu_\ell(\alpha),k}^{\,2}.
\end{aligned}
\]
where \(j_{\rho,k}\) is the \(k\)-th positive zero of the Bessel function \(J_\rho\). The index \(\ell\) is the spherical-harmonic degree and \(k\) is the radial zero index.

For the two competing branches, these orders are
\[
\nu_0(\alpha)=\frac{n+\alpha-2}{2-\alpha},
\qquad
\nu_1(\alpha)=\frac{2}{2-\alpha}
\sqrt{n-1+\frac{(n+\alpha-2)^2}{4}}.
\]
The critical exponent \(\alpha_n^*\) is characterized by
\begin{equation}\label{eq:critical-alpha}
j_{\nu_1(\alpha_n^*),1}=j_{\nu_0(\alpha_n^*),2}.
\end{equation}

\begin{theorem}\label{thm:main}
For every integer \(n\geq2\), there is a unique \(\alpha_n^*\in(0,2)\) satisfying \eqref{eq:critical-alpha}. The second eigenvalue of \eqref{eq:main}, counted with multiplicity, is given by
\[
\lambda_2(\alpha)=
\begin{cases}
\lambda_{1,1}(\alpha)<\lambda_{0,2}(\alpha),
&0\leq\alpha<\alpha_n^*,\\[2mm]
\lambda_{1,1}(\alpha)=\lambda_{0,2}(\alpha),
&\alpha=\alpha_n^*,\\[2mm]
\lambda_{0,2}(\alpha)<\lambda_{1,1}(\alpha),
&\alpha_n^*<\alpha<2.
\end{cases}
\]
For \(0\leq\alpha<\alpha_n^*\), the second eigenspace has dimension \(n\) and consists of degree-one angular modes; every nonzero second eigenfunction has an equatorial hyperplane as its nodal set in \(B_1\). For \(\alpha_n^*<\alpha<2\), the second eigenspace is one-dimensional and radial, and its nodal set is a sphere centered at the origin. At \(\alpha=\alpha_n^*\), the second eigenspace is the direct sum of these two spaces and has dimension \(n+1\).
\end{theorem}

The operator has a direct transient-heat interpretation. Consider a radially graded sphere of radius \(R\), with temperature deviation \(\theta=T-T_b\) from a boundary temperature \(T_b\) held fixed. Fourier conduction with constant volumetric heat capacity \(C_v\) and conductivity
\[
k(r)=k_s\left(\frac rR\right)^\alpha
\]
is governed by
\[
C_v\,\partial_t\theta=\divergence\bigl(k(r)\nabla\theta\bigr),
\qquad \theta|_{\partial B_R}=0.
\]
Under \(y=x/R\) and \(\tau=k_s t/(C_vR^2)\), this becomes
\(\partial_\tau\theta=\divergence_y(|y|^\alpha\nabla_y\theta)\). Thus the eigenvalues in Theorem~\ref{thm:main} are dimensionless decay rates, with physical rates \(k_s\lambda_j/(C_vR^2)\). After the positive ground-state contribution, the second mode is the slowest sign-changing part of a generic transient: it has an angular nodal plane for \(\alpha<\alpha_n^*\) and a concentric nodal sphere for \(\alpha>\alpha_n^*\). At the threshold these two relaxation patterns have the same decay rate.

Radially graded conductivity and transient heat conduction in spherical functionally graded materials are established modeling settings \cite{MartinFGM,DeloueiFGM}. The profile above is an idealized low-conductivity-core limit because \(k(0)=0\) for \(\alpha>0\). A material with positive central conductivity would instead use, for example,
\(k_c+(k_s-k_c)(r/R)^\alpha\) with \(k_c>0\); persistence of the mode transition for that regularized profile is not covered here. Likewise, a spatially varying heat capacity leads to a different weighted eigenvalue problem.

The closest bounded-ball comparison we found is a recent preprint of Mao, Sun, and Zeng on the density-weighted problem
\(-\Delta u=\lambda w(x)u\). For \(w(r)=r^\alpha\), they separate variables and give Bessel orders
\(\nu_\ell^{\mathrm{den}}=(\ell+(n-2)/2)/(1+\alpha/2)\); in that model the degree-one mode is identified as the second mode \cite{MaoSunZeng}. For \(\alpha\geq0\), its order gap is \(\nu_1^{\mathrm{den}}-\nu_0^{\mathrm{den}}=2/(2+\alpha)\leq1\), and Bessel-zero interlacing gives \(j_{\nu_1^{\mathrm{den}},1}<j_{\nu_0^{\mathrm{den}},2}\). Here the weight instead multiplies the gradient energy, so the Rayleigh quotient is
\(\int_{B_1}|x|^\alpha|\nabla u|^2\,dx/\int_{B_1}|u|^2\,dx\), rather than
\(\int_{B_1}|\nabla u|^2\,dx/\int_{B_1}|x|^\alpha|u|^2\,dx\). The corresponding Bessel orders and mode comparison are different.
For heat conduction, these are also different material mechanisms: conductivity grading with constant heat capacity versus heat-capacity grading with constant conductivity.

The same principal coefficient as in \eqref{eq:main} appears in the whole-space problem studied by Mihailescu and Repov\v{s}, but their equation has a variable, possibly sign-changing right-hand-side factor \(g(x)\), and their main result is existence of an unbounded sequence of eigenvalues under assumptions on \(g\) \cite{MihailescuRepovs}. It does not identify the second eigenvalue on a bounded ball with \(g\equiv1\). Related results for nonlinear eigenvalue problems include the nonradiality of second eigenfunctions of the unweighted Dirichlet \(p\)-Laplacian on a ball for $p>1$, established by Anoop et.al.~\cite{AnoopDrabekSasi}, and nodal-set results for least-energy sign-changing solutions in Steiner-symmetric domains, obtained by Bobkov and Kolonitskii~\cite{bk2019}. In the resonant case considered by the latter authors, these solutions are second eigenfunctions of the Dirichlet \(p\)-Laplacian. The present work studies the radial to degree-one eigenvalue crossing for a weighted linear divergence form operator.

The separated spectrum itself follows from the radial Bessel equation. The main point here is the one-crossing result for the coupled Bessel orders in \eqref{eq:critical-alpha}. 
The proof combines the order derivative formula for Bessel zeroes with a lower bound for the first zero and an estimate for the resulting integral.

\section{Spectral separation}\label{sec:spectral-separation}

We begin by establishing that the spectrum is discrete and deriving the eigenvalues obtained by separation of variables.

\begin{proposition}\label{prop:spectrum}
For \(n\geq2\) and \(0\leq\alpha<2\), the form \(\mathfrak a_\alpha\) on \(\D_\alpha\) has compact resolvent in \(L^2(B_1)\). Its eigenvalues, with multiplicity, are
\[
\lambda_{\ell,k}(\alpha)
=\frac{(2-\alpha)^2}{4}\,j_{\nu_\ell(\alpha),k}^{\,2},
\qquad \ell=0,1,2,\ldots,\quad k=1,2,\ldots .
\]
For each pair \((\ell,k)\), this eigenvalue has angular multiplicity
\(d_{n,\ell}:=\dim\mathcal H_\ell\), where \(\mathcal H_\ell\) is the space of
spherical harmonics of degree \(\ell\); multiplicities add if distinct pairs
give the same eigenvalue.
\end{proposition}

\begin{proof}
For \(n\geq2\) and \(0<\alpha<2\), extend \(u\in C_c^\infty(B_1)\) by zero to \(\mathbb R^n\) and apply the Caffarelli--Kohn--Nirenberg (CKN) inequality \cite[(1.1)--(1.7), pp.~259--260]{CKN}. In the notation of that paper, choose the interpolation parameter \(a=1\), the weight parameter \(\alpha_{\mathrm{CKN}}=\alpha/2\) associated to the gradient, and \(\sigma=0,\ \beta>-1\); take \(p=q=2\) and output exponent
\[
q_\alpha:=\frac{2n}{n-2+\alpha}>2.
\]
Then \(\gamma=a\sigma+(1-a)\beta=0\), and the dimensional-balance condition (1.5) reads
\[
\frac{1}{q_\alpha}=\frac12+\frac{\alpha_{\mathrm{CKN}}-1}{n}
=\frac{n-2+\alpha}{2n}.
\]
The positivity assumptions (1.2) hold, and \(0<\alpha_{\mathrm{CKN}}<1\) gives the required weight restriction. Hence
\[
\|u\|_{L^{q_\alpha}(B_1)}^2
\leq C\int_{B_1}|x|^\alpha|\nabla u|^2\,dx.
\]
When \(\alpha=0\), use the ordinary Sobolev inequality; for \(n=2\), any finite exponent \(q>2\) is available. Consequently, for each fixed \(n\geq2\) and \(0\leq\alpha<2\), there exist \(q>2\) and \(C>0\) such that
\begin{equation}\label{eq:weighted-sobolev}
\|u\|_{L^q(B_1)}^2
\leq C\int_{B_1}|x|^\alpha|\nabla u|^2\,dx,
\qquad u\in C_c^\infty(B_1).
\end{equation}
By density, \eqref{eq:weighted-sobolev} extends to \(\D_\alpha\).
Since \(q>2\) and \(B_1\) has finite measure, Hölder's inequality also gives
\[
\|u\|_{L^2(B_1)}^2\leq |B_1|^{1-2/q}\|u\|_{L^q(B_1)}^2
\leq C|B_1|^{1-2/q}\mathfrak a_\alpha[u],\qquad u\in\D_\alpha.
\]
Thus the form is coercive and the operator has no zero eigenvalue.
On every annulus \(B_1\setminus\overline{B_\varepsilon}\), the weight is bounded above and below by positive constants. Hence a bounded sequence in \(\D_\alpha\) is bounded in \(H^1\) there, and Rellich's theorem gives compactness in \(L^2\) on each such annulus. Near the origin, \eqref{eq:weighted-sobolev} and Hölder's inequality give
\[
\int_{B_\varepsilon}|u|^2\,dx
\leq |B_\varepsilon|^{1-2/q}\|u\|_{L^q(B_1)}^2
\leq C\varepsilon^{n(1-2/q)}\|u\|_{\D_\alpha}^2,
\]
which tends to zero uniformly on bounded subsets of \(\D_\alpha\). A diagonal argument therefore gives compactness of \(\D_\alpha\hookrightarrow L^2(B_1)\).

Spherical harmonics give a complete orthogonal decomposition of
\(L^2(\mathbb S^{n-1})\) and diagonalize the angular part of the form.
Because the coefficient \(r^\alpha\) is radial, this decomposes both the
\(L^2\) inner product and \(\mathfrak a_\alpha\) into orthogonal radial
problems, first for finite spherical-harmonic sums and then, by closure, on
\(\D_\alpha\). Thus solving the radial problem for each degree \(\ell\)
exhausts the spectrum; each radial eigenvalue contributes multiplicity
\(d_{n,\ell}\).

Let \(Y_\ell\) be a spherical harmonic of degree \(\ell\), so
\[
-\Delta_{\mathbb S^{n-1}}Y_\ell=\ell(\ell+n-2)Y_\ell.
\]
For \(u(r,\omega)=R_\ell(r)Y_\ell(\omega)\), the polar-coordinate divergence formula is
\[
\operatorname{div}\bigl(r^\alpha\nabla u\bigr)
=r^{1-n}\bigl(r^{n-1+\alpha}R_\ell'(r)\bigr)'Y_\ell(\omega)
+r^{\alpha-2}R_\ell(r)\Delta_{\mathbb S^{n-1}}Y_\ell(\omega).
\]
Substituting this identity into the eigenvalue equation and multiplying by \(r^{n-1}\) gives the radial equation
\begin{equation}\label{eq:radial-ode}
-\bigl(r^{n-1+\alpha}R_\ell'(r)\bigr)'
+\ell(\ell+n-2)r^{n-3+\alpha}R_\ell(r)
=\lambda r^{n-1}R_\ell(r).
\end{equation}
Put
\[
L_\ell=\ell(\ell+n-2),\qquad
a=\frac{n+\alpha-2}{2};
\]
then \(n-1+\alpha=2a+1\). Dividing \eqref{eq:radial-ode} by
\(r^{n-1+\alpha}\) gives
\begin{equation}\label{eq:radial-expanded}
R_\ell''+\frac{2a+1}{r}R_\ell'
+\left(\lambda r^{-\alpha}-\frac{L_\ell}{r^2}\right)R_\ell=0.
\end{equation}
Now set \(q=2-\alpha\), \(b=q/2\), and make the substitution
\[
x=\frac{\sqrt{\lambda}}{b}r^b
=\frac{2\sqrt{\lambda}}{q}r^{q/2},
\qquad R_\ell(r)=r^{-a}v(x).
\]
Here \(x'=bx/r\). Direct differentiation yields
\[
R_\ell'=r^{-a-1}\bigl(-av+bxv'\bigr),\qquad
R_\ell''=r^{-a-2}\bigl(a(a+1)v+b(b-2a-1)xv'+b^2x^2v''\bigr).
\]
Combining these expressions gives
\[
R_\ell''+\frac{2a+1}{r}R_\ell'
=r^{-a}\left((x')^2v''+
\left(x''+\frac{x'}r\right)v'-\frac{a^2}{r^2}v\right),
\]
where \(v'\) and \(v''\) denote derivatives with respect to \(x\). Since
\(x''+x'/r=b^2x/r^2\), \((x')^2=b^2x^2/r^2\), and
\(\lambda r^{-\alpha}=\lambda r^{q-2}=b^2x^2/r^2\), equation
\eqref{eq:radial-expanded}, after multiplication by \(r^2/b^2\), becomes
\[
x^2v''+xv'+\left(x^2-\frac{a^2+L_\ell}{b^2}\right)v=0.
\]
This is Bessel's equation of order
\[
\nu_\ell(\alpha)=\frac{\sqrt{a^2+L_\ell}}{b}
=\frac{2}{2-\alpha}
\sqrt{\ell(\ell+n-2)+\frac{(n+\alpha-2)^2}{4}}.
\]
Thus \(v=A J_{\nu_\ell}(x)+B Y_{\nu_\ell}(x)\). To determine which branch belongs to the Friedrichs form domain, put
\(\sigma_\ell=\sqrt{a^2+L_\ell}\). As \(r\to 0\),
\[
r^{-a}J_{\nu_\ell}(x)\asymp r^{-a+\sigma_\ell},
\qquad
r^{-a}Y_{\nu_\ell}(x)\asymp r^{-a-\sigma_\ell}
\quad(\sigma_\ell>0).
\]
For the second branch, its radial gradient energy behaves like
\[
\int_0^1 r^{n-1+\alpha}
\left|\frac{d}{dr}r^{-a-\sigma_\ell}\right|^2\,dr
\asymp\int_0^1r^{-1-2\sigma_\ell}\,dr=\infty.
\]
For \(\sigma_\ell>0\), the regular branch has Frobenius exponent
\(\sigma_\ell-a\). Its radial and angular energy densities are
\(O(r^{-1+2\sigma_\ell})\), so its full weighted gradient energy near the
origin is finite. We also check membership in the Friedrichs closure. Write
\(\Phi_\ell(r,\omega)=r^{-a}J_{\nu_\ell}(x)Y_\ell(\omega)\), and choose a smooth
radial cutoff \(\chi_\varepsilon\) which vanishes for \(r\leq\varepsilon\),
equals one for \(r\geq2\varepsilon\), and satisfies
\(|\chi_\varepsilon'|\leq C/\varepsilon\). The Frobenius behavior gives
\[
\int_{B_1}|x|^\alpha
\bigl|\nabla((1-\chi_\varepsilon)\Phi_\ell)\bigr|^2\,dx
=O(\varepsilon^{2\sigma_\ell}),
\qquad
\|(1-\chi_\varepsilon)\Phi_\ell\|_{L^2(B_1)}\longrightarrow0.
\]
For a solution satisfying the Dirichlet condition at \(r=1\),
\(\chi_\varepsilon\Phi_\ell\) belongs to \(H_0^1(B_1\setminus
\overline{B_\varepsilon})\); on this annulus the weight is bounded above and
below, so its zero extension belongs to \(\D_\alpha\). Passing to the limit
shows that the regular solution lies in \(\D_\alpha\). The only case
\(\sigma_\ell=0\) is \(n=2,\alpha=0,\ell=0\); there \(J_0(x)\) is smooth at the
origin and, when it satisfies the Dirichlet condition, belongs to the usual
space \(H_0^1(B_1)=\D_0\), whereas the second solution is logarithmic and has
infinite energy. Thus the Friedrichs condition selects \(B=0\); after fixing
the irrelevant multiplicative constant by \(A=1\), the admissible solution is
\[
R_\ell(r)=r^{-(n+\alpha-2)/2}
J_{\nu_\ell(\alpha)}
\left(\frac{2\sqrt\lambda}{q}r^{q/2}\right).
\]
The Dirichlet condition at \(r=1\) requires
\[
\frac{2\sqrt\lambda}{q}=j_{\nu_\ell(\alpha),k},
\]
and therefore, since \(q=2-\alpha\),
\[
\lambda=\lambda_{\ell,k}(\alpha)
=\frac{(2-\alpha)^2}{4}\,j_{\nu_\ell(\alpha),k}^{\,2}.
\]
The positive zeroes are simple by uniqueness for the Bessel equation, so each
radial sector contributes one eigenfunction for each \(k\). This proves the
stated formula and multiplicities.
\end{proof}

At \(\alpha=0\), the order reduces to
\(\nu_\ell(0)=\ell+(n-2)/2\), the standard Bessel order for the Dirichlet
Laplacian on a ball. This provides a check on the change of variables.

Since \(\nu_\ell(\alpha)\) is strictly increasing in \(\ell\), and
\(j_{\rho,k}\) is strictly increasing in both \(\rho\geq0\) and \(k\)
\cite{DLMF}, the first eigenvalue is \(\lambda_{0,1}\), which is simple
because \(d_{n,0}=1\). Every mode with \(\ell\geq2\) lies strictly above
\(\lambda_{1,1}\), and for \(\ell=1\), every mode with \(k\geq2\) also lies
strictly above \(\lambda_{1,1}\). The radial modes with \(k\geq3\) lie
strictly above \(\lambda_{0,2}\). Thus the only candidates for the second
eigenvalue, counted with multiplicity, are \(\lambda_{1,1}\) and
\(\lambda_{0,2}\). Consequently,
\begin{equation}\label{eq:second-candidates}
\lambda_2(\alpha)=\min\{\lambda_{1,1}(\alpha),\lambda_{0,2}(\alpha)\}.
\end{equation}

\section{A unique crossing of the two branches}

It is convenient to use the radial order as parameter. Put
\[
\nu=\nu_0(\alpha)=\frac{n}{2-\alpha}-1,\qquad
c_n=\frac{4(n-1)}{n^2},
\qquad
\mu_n(\nu)=\sqrt{\nu^2+c_n(\nu+1)^2}.
\]
As \(\alpha\) increases from \(0\) to \(2\), \(\nu\) increases from
\[
a_n:=\frac{n-2}{2}
\quad\text{to}\quad+\infty,
\]
and \(\nu_1(\alpha)=\mu_n(\nu)\). Define
\begin{equation}\label{eq:Delta}
\Delta_n(\nu)=j_{\mu_n(\nu),1}-j_{\nu,2},
\qquad \nu\geq a_n.
\end{equation}

We use Watson's formula for the order derivative of a Bessel zero:
\begin{equation}\label{eq:Watson}
\frac{\partial j_{\rho,k}}{\partial\rho}
=2j_{\rho,k}\int_0^\infty
K_0(2j_{\rho,k}\sinh t)e^{-2\rho t}\,dt,
\qquad \rho>0.
\end{equation}
See, for example, \cite[\S15.6, Eq.~(3), p.~508]{watson}. The following estimate will control the ratio of these derivatives at a crossing.

\begin{lemma}\label{lem:K0-mean}
For \(x\geq1\) and \(\rho\geq0\), define
\[
I_\rho(x)=\int_0^\infty K_0(2x\sinh t)e^{-2\rho t}\,dt.
\]
For \(x\geq1\) and \(\rho\geq0\), this integral is finite and positive:
near \(t=0\), \(K_0(2x\sinh t)=O(1+|\log t|)\), while as \(t\to\infty\)
it decays super-exponentially.
Then
\[
\frac{\int_0^\infty tK_0(2x\sinh t)e^{-2\rho t}\,dt}
{I_\rho(x)}
<\frac{1}{2x}.
\]
Consequently, for every \(\delta>0\),
\begin{equation}\label{eq:I-ratio}
\frac{I_{\rho+\delta}(x)}{I_\rho(x)}
>\exp\left(-\frac{\delta}{x}\right).
\end{equation}
\end{lemma}

\begin{proof}
As \(t\to0\), \(2x\sinh t\sim 2xt\), and the small-argument
behavior \(K_0(z)=O(1+|\log z|)\) shows that the integrand is
\(O(1+|\log t|)\), which is integrable near zero. As \(t\to\infty\),
\(2x\sinh t\sim xe^t\); the large-argument estimate
\(K_0(z)=O(z^{-1/2}e^{-z})\) gives integrability at infinity. Finally,
\(K_0(z)>0\) for \(z>0\), so \(I_\rho(x)>0\). These standard endpoint
estimates for \(K_0\) are recorded in \cite[\S10.30, \S10.40]{DLMF}.
The same bounds, with an extra factor \(t\), show that \(A_\rho(x)\) below is
finite as well.
Let \(w_x(t):=K_0(2x\sinh t)\) and
\[
A_\rho(x):=\int_0^\infty t w_x(t)e^{-2\rho t}\,dt,
\qquad M_\rho(x):=\frac{A_\rho(x)}{I_\rho(x)}.
\]
For \(\delta>0\), set \(h_\delta(t)=e^{-2\delta t}\). Expanding the difference
of the two quotients and symmetrizing in \(s\) and \(t\) gives
\[
\begin{aligned}
M_{\rho+\delta}(x)-M_\rho(x)
={}&\frac{1}{2I_{\rho+\delta}(x)I_\rho(x)}
\int_0^\infty\!\!\int_0^\infty
(t-s)\bigl(h_\delta(t)-h_\delta(s)\bigr)\\
&\hspace{35mm}\cdot w_x(t)w_x(s)e^{-2\rho(t+s)}\,dt\,ds.
\end{aligned}
\]
Because \(h_\delta\) is decreasing, the factor
\((t-s)(h_\delta(t)-h_\delta(s))\) is nonpositive. Therefore
\(M_{\rho+\delta}(x)\leq M_\rho(x)\), and in particular
\(M_\rho(x)\leq M_0(x)\).

With \(y=\sinh t\), using \(\operatorname{arsinh} y\leq y\) and
\((1+y^2)^{-1/2}\geq1-y^2/2\) for $y\ge 0$, we obtain 
\[
\begin{aligned}
\int_0^\infty tK_0(2x\sinh t)\,dt
&\leq \int_0^\infty yK_0(2xy)\,dy
\overset{\text{\cite[\S10.43(iv)]{DLMF}}}{=}\frac{1}{4x^2},\\
\int_0^\infty K_0(2x\sinh t)\,dt
&\geq \int_0^\infty (1-y^2/2)K_0(2xy)\,dy\\
&\overset{\text{\cite[\S10.43(iv)]{DLMF}}}{=}\frac{\pi}{4x}-\frac{\pi}{32x^3}.
\end{aligned}
\]
Using the standard \(K_0\) integrals in \cite[\S10.43(iv)]{DLMF}, we get
\[
M_0(x)\leq
\frac{1}{\pi x(1-\frac{1}{8x^2})}
<\frac{1}{2x},
\qquad x\geq1.
\]
Finally, the integral form of Jensen's inequality for the convex function
\(t\mapsto e^{-2\delta t}\) gives
\[
\begin{aligned}
\frac{I_{\rho+\delta}(x)}{I_\rho(x)}
&=\frac{1}{I_\rho(x)}\int_0^\infty
e^{-2\delta t}w_x(t)e^{-2\rho t}\,dt\\
&\geq \exp\!\left(-\frac{2\delta}{I_\rho(x)}
\int_0^\infty t w_x(t)e^{-2\rho t}\,dt\right)\\
&=e^{-2\delta M_\rho(x)}
>e^{-\delta/x}.
\end{aligned}
\]
\end{proof}

\begin{lemma}\label{lem:crossing-order}
If \(\Delta_n(\nu)=0\), then
\[
\mu_n(\nu)>\nu+2
\quad\text{and}\quad
j_{\mu_n(\nu),1}>\mu_n(\nu)+2.
\]
\end{lemma}

\begin{proof}
Fix a zero and write
\[
\mu=\mu_n(\nu),\qquad
x=j_{\mu,1}=j_{\nu,2},\qquad
\delta=\mu-\nu.
\]
Since \(\nu\geq a_n\geq0\), the standard ordering of positive Bessel zeroes gives \(x=j_{\nu,2}\geq j_{0,2}>1\) \cite{DLMF}; thus Lemma~\ref{lem:K0-mean} applies.
The recurrence relations
\[
J_{\nu+1}(x)=\frac{\nu}{x}J_\nu(x)-J_\nu'(x),
\qquad
J_{\nu+2}(x)=\frac{2(\nu+1)}{x}J_{\nu+1}(x)-J_\nu(x)
\]
show that \(J_{\nu+2}(j_{\nu,2})<0\): the derivative \(J_\nu'(j_{\nu,2})\) is positive, while \(J_{\nu+2}\) is positive near zero. Hence
\[
j_{\nu+2,1}<j_{\nu,2}=j_{\mu,1}.
\]
Since the first Bessel zero is strictly increasing in its order, \(\mu>\nu+2\).

Lorch's lower bound \cite{Lorch},
\[
j_{\rho,1}^2>(\rho+1)(\rho+5),\qquad \rho>-1,
\]
implies \(j_{\rho,1}>\rho+2\) for \(\rho\geq0\). Applying it with \(\rho=\mu\) proves the second assertion.
\end{proof}

\begin{proposition}\label{prop:upward}
Every zero of \(\Delta_n\) is a strict upward crossing:
\[
\Delta_n'(\nu)>0
\qquad\text{whenever }\Delta_n(\nu)=0.
\]
\end{proposition}

\begin{proof}
Fix a zero, and retain \(\mu,\nu,x,\delta\) from Lemma~\ref{lem:crossing-order}.
At this zero \(\nu>0\). If \(n>2\), then \(\nu\geq a_n>0\); if \(n=2\),
then \(\Delta_2(0)=j_{1,1}-j_{0,2}<0\), so a zero cannot occur at \(\nu=0\).
Thus Watson's formula applies at both orders \(\nu\) and \(\mu\).
Differentiating \(\mu^2=\nu^2+c_n(\nu+1)^2\) gives
\[
\mu'=\frac{\nu+c_n(\nu+1)}{\mu}.
\]
Using \(c_n(\nu+1)^2=\mu^2-\nu^2=\delta(\mu+\nu)\), this becomes
\[
\mu'=1+\frac{\delta(\mu-1)}{\mu(\nu+1)}.
\]
Set \(s=\delta(\mu-1)/[\mu(\nu+1)]>0\). Then
\[
\log\mu'=\log(1+s)>
\frac{s}{1+s}
=\frac{\delta(\mu-1)}{\mu^2+\nu}.
\]
By Lemma~\ref{lem:crossing-order},
\[
x(\mu-1)>(\mu+2)(\mu-1)
=\mu^2+\mu-2>\mu^2+\nu,
\]
so
\begin{equation}\label{eq:mu-prime-bound}
\log\mu'>\frac{\delta}{x}.
\end{equation}

At the crossing, formula \eqref{eq:Watson} gives
\[
\Delta_n'(\nu)=2x\bigl(\mu'I_\mu(x)-I_\nu(x)\bigr).
\]
As in Lemma~\ref{lem:crossing-order}, \(x=j_{\nu,2}\geq j_{0,2}>1\), so the
hypothesis \(x\geq1\) in Lemma~\ref{lem:K0-mean} is satisfied here.
Lemma~\ref{lem:K0-mean} and \eqref{eq:mu-prime-bound} imply
\[
\frac{I_\mu(x)}{I_\nu(x)}
=\frac{I_{\nu+\delta}(x)}{I_\nu(x)}
>e^{-\delta/x}
>\frac{1}{\mu'}.
\]
Since \(x>0\) and \(I_\nu(x)>0\), we can write
\[
\Delta_n'(\nu)
=2xI_\nu(x)\left(
\mu'\frac{I_\mu(x)}{I_\nu(x)}-1\right)>0.
\]
\end{proof}

\begin{proof}[Proof of Theorem~\ref{thm:main}]
At \(\nu=a_n=(n-2)/2\), one has \(\mu_n(\nu)=\nu+1\). The classical interlacing \cite{DLMF}
\[
j_{\nu+1,1}<j_{\nu,2}
\]
therefore gives \(\Delta_n(a_n)<0\). As \(\nu\to\infty\),
\[
\mu_n(\nu)=\sqrt{1+c_n}\,\nu+O(1).
\]
For each fixed \(k\), the large-order Bessel-zero expansion gives
\(j_{\rho,k}=\rho+O(\rho^{1/3})\); see \cite[\S10.21(vii)]{DLMF}. Hence
\[
\Delta_n(\nu)
=\bigl(\sqrt{1+c_n}-1\bigr)\nu+O(\nu^{1/3})
\longrightarrow+\infty.
\]
There is at least one zero. By Proposition~\ref{prop:upward}, every zero
has positive derivative, so \(\Delta_n\) is negative just to its left and
positive just to its right. If there were two zeroes, continuity would force
an intervening zero at which the function does not cross from negative to
positive, a contradiction. Hence the zero is unique, which proves the
existence and uniqueness of \(\alpha_n^*\).

The ordering in the theorem follows from \eqref{eq:second-candidates}, because \(\nu\) is strictly increasing in \(\alpha\) and the unique zero changes the sign of \(\Delta_n\) from negative to positive. The degree-one spherical harmonics are precisely \(Y_1(\omega)=a\cdot\omega\), \(a\in\R^n\). The first radial factor for this mode has no interior zero, so every nonzero degree-one eigenfunction has nodal set \(a\cdot x=0\) inside \(B_1\). The second radial eigenfunction has exactly one interior zero, at
\[
r_*=
\left(\frac{j_{\nu_0(\alpha),1}}{j_{\nu_0(\alpha),2}}\right)^{2/(2-\alpha)},
\]
and therefore has nodal set \(\{|x|=r_*\}\). At the crossing, the two eigenspaces have dimensions \(n\) and \(1\), respectively, and the strict ordering of all other modes shows that their direct sum is the full second eigenspace.
\end{proof}

\begin{remark}
At \(\alpha=\alpha_n^*\), the second eigenspace contains a radial eigenfunction as well as nonradial degree-one eigenfunctions. Thus a statement that every second eigenfunction is nonradial must exclude the critical exponent. For \(\alpha>\alpha_n^*\), the second eigenfunction is radial.
\end{remark}

\begin{remark}
This paper treats only the linear case \(p=2\). One natural direction is to
study whether an analogous radial-to-nonradial transition occurs for the
weighted \(p\)-Laplacian
\[
-\operatorname{div}\bigl(|x|^\alpha|\nabla u|^{p-2}\nabla u\bigr)
=\lambda|u|^{p-2}u,\qquad p\ne2,
\]
using variational methods in place of the Bessel separation. A second question
is whether the crossing persists for a conductivity profile with a positive
central value, such as \(k_c+(k_s-k_c)(r/R)^\alpha\) with
\(0<k_c<k_s\), and how the threshold depends on \(k_c\). For this regularized
linear profile, angular modes still decouple, but the resulting radial
equations are no longer Bessel equations.
\end{remark}

{\bf Acknowledgement:}  The author is particularly grateful to dr. Nirjan Biswas during his visit to \href{https://kma.upol.cz/en}{\em Department of mathematical analysis and applications of mathematics, Palack\'y University Olomouc, Czech Republic} for useful discussions on this topic. 

\section*{Declaration of generative AI and AI-assisted technologies in the manuscript preparation process}
During the preparation of this work the author(s) used GPT-6  (OpenAI) in order to assist with manuscript editing, the manual checking and verification of mathematical proofs and derivations verify cited references. After using this tool/service, the author(s) independently reviewed and edited the content as needed and take(s) full responsibility for the content of the published article.

\end{document}